\documentclass[11pt,reqno]{amsart}
\usepackage[a4paper,margin=24mm]{geometry}
\usepackage[T1]{fontenc}
\usepackage{lmodern}
\usepackage{amssymb}
\usepackage[hidelinks]{hyperref}

\numberwithin{equation}{section}
\newtheorem{theorem}{Theorem}[section]
\newtheorem{lemma}[theorem]{Lemma}
\theoremstyle{remark}
\newtheorem*{remark}{Remark}

\newcommand{\Z}{\mathbb{Z}}
\newcommand{\Q}{\mathbb{Q}}

\title{Proofs of two conjectures on Ap\'ery-like numbers $S_n$}

\author{Yu-Tian Li}
\address[Yu-Tian Li]{School of Mathematics and Statistics, Nanfang College,
  \newline\indent Guangzhou, Guangdong 510970, China}
\email{\href{mailto:yutianlee@gmail.com}{yutianlee@gmail.com}}

\author{Zhi-Hong Sun}
\address[Zhi-Hong Sun]{School of Mathematics and Statistics,
  Huaiyin Normal University,
  \newline\indent Huaian, Jiangsu 223300, China}
\email{\href{mailto:zhsun@hytc.edu.cn}{zhsun@hytc.edu.cn}}
\urladdr{\url{https://maths.hytc.edu.cn/szh.htm}}


\hypersetup{
  pdftitle={Proofs of two conjectures on Ap\'ery-like numbers S\_n},
  pdfauthor={Yu-Tian Li and Zhi-Hong Sun}
}

\begin{document}

\begin{abstract}
We prove Conjectures 2.2 and 2.3 of Z.-H. Sun on the Ap\'ery-like
numbers $S_n$ (\emph{International Journal of Number Theory}
\textbf{13} (2017), 835--851). For primes $p\equiv1,3\pmod8$, we
differentiate a terminating Watson identity and interpolate a
polynomial modulo $p^2$ to express $S_{(p-1)/2}$ in terms of a
known binomial sum. A two-digit expansion then gives the congruence
for $S_{(p^2-1)/2}$ modulo $p^2$. For primes $p\equiv5,7\pmod8$,
we prove $S_{(p^2-1)/2}\equiv p^2\pmod{p^3}$ by showing that every
coefficient of an auxiliary polynomial is divisible by $p$.
Delaygue's digit-divisibility theorem gives
$p^r\mid S_{(p^r-1)/2}$ for every integer $r\ge1$.
\end{abstract}

\maketitle

\section{Introduction}

The Ap\'ery-like numbers $S_n$ are given by
\begin{align}
 S_n &= \sum_{k=0}^n \binom nk \binom{2k}k \binom{2n-2k}{n-k}
        \label{eq:S-convolution}\\
     &= \sum_{k=0}^{\lfloor n/2\rfloor}
        4^{n-2k}\binom n{2k}\binom{2k}k^2.
        \label{eq:S-even}
\end{align}
They satisfy the recurrence
\begin{equation}\label{eq:recurrence}
 S_0=1,\quad S_1=4,\quad
 (n+1)^2S_{n+1}=4(3n(n+1)+1)S_n-32n^2S_{n-1}\quad(n\ge 1).
\end{equation}
For these identities and the recurrence, see Sun
\cite[(1.3), (1.5), and (1.6)]{S2017}.

Let $f_n=\sum_{k=0}^n\binom nk^3$ be the $n$th Franel number.
Ji and Sun \cite[Theorem~8]{JS} proved that for every prime
$p\equiv 5,7\pmod 8$,
\[
 S_{(p^2-1)/2}\equiv f_{(p^2-1)/2}\pmod{p^3}
 \quad\text{and}\quad
 S_{(p^2-1)/2}\equiv f_{(p^2-1)/2}\equiv 0\pmod{p^2}.
\]
In this paper we prove the following two conjectures of Sun
\cite[Conjectures 2.2 and 2.3]{S2017}.

\begin{theorem}[Sun's Conjecture 2.2]\label{thm:split}
Let $p$ be a prime with $p\equiv1,3\pmod8$.
Write $p=x^2+2y^2$ with $x,y\in\Z$. Then
\begin{align}
 S_{(p-1)/2}&\equiv(5\cdot2^{p-1}-1)x^2-2p\pmod{p^2},
       \label{eq:split-p}\\
 S_{(p^2-1)/2}&\equiv4(5\cdot2^{p-1}-1)x^4-16x^2p
       \pmod{p^2}.\label{eq:split-p2}
\end{align}
\end{theorem}

\begin{theorem}[Sun's Conjecture 2.3]\label{thm:inert}
Let $p$ be a prime with $p\equiv5,7\pmod8$. Then
\begin{align}
 S_{(p^2-1)/2}&\equiv p^2\pmod{p^3},\label{eq:inert-p2}\\
 S_{(p^r-1)/2}&\equiv0\pmod{p^r}\qquad(r\ge1).
       \label{eq:inert-all}
\end{align}
\end{theorem}

\begin{remark}
We use the supercongruences \eqref{eq:CM-A} and \eqref{eq:CM-B}
to prove Theorem~\ref{thm:split} and Delaygue's theorem
\cite[Theorem~2]{Delaygue} to prove \eqref{eq:inert-all}.
For $r=2$, Watson's identity and elementary factorial congruences
give the sharper result \eqref{eq:inert-p2}.
\end{remark}

Write $(z)_k=z(z+1)\cdots(z+k-1)$, with $(z)_0=1$, and
$H_n=\sum_{j=1}^n1/j$, with $H_0=0$. We take congruences of rational
numbers with denominators prime to $p$ in the ring $\Z_p$ of $p$-adic
integers. Polynomial congruences are coefficientwise.

The duplication formula for rising factorials in \eqref{eq:S-even} gives
\begin{equation}\label{eq:S-hyper}
 S_n=4^n\sum_{k=0}^{\lfloor n/2\rfloor}
 \frac{(-n/2)_k((1-n)/2)_k(1/2)_k}{(k!)^3}.
\end{equation}

\section{A finite Watson identity and its derivative}

For each integer $d\ge0$, define the polynomial $T_d\in\Q[z]$ by
\begin{equation}\label{eq:T-definition}
 T_d(z)=\sum_{k=0}^d
 \frac{(-d)_k(d+1+z)_k(1/2)_k}{(k!)^3}.
\end{equation}

\begin{lemma}\label{lem:Watson}
If $d$ is even, then
\begin{equation}\label{eq:Watson-derivative}
 T_d(0)=4^{-d}\binom d{d/2}^{\!2},\qquad
 T_d'(0)=T_d(0)\left(\frac32H_d-H_{d/2}\right).
\end{equation}
If $d$ is odd, then $T_d(0)=0$.
\end{lemma}

\begin{proof}
For $z$ near zero, the Jacobi polynomial has the expansion
\[
 \frac{d!}{(1+z)_d}P_d^{(z,-z)}(1-2t)
 =\sum_{k=0}^d\frac{(-d)_k(d+1)_k}{(1+z)_k\,k!}\,t^k.
\]
Integrating term by term and using
\[
 \frac1\pi\int_0^1\frac{t^k}{\sqrt{t(1-t)}}\,dt
 =\frac{(1/2)_k}{k!},
\]
we obtain (see also \cite{KCL})
\begin{equation}\label{eq:Jacobi-integral}
 \sum_{k=0}^d\frac{(-d)_k(d+1)_k(1/2)_k}{(1+z)_k(k!)^2}
 =\frac{d!}{(1+z)_d}\cdot\frac1\pi\int_0^1
 \frac{P_d^{(z,-z)}(1-2t)}{\sqrt{t(1-t)}}\,dt.
\end{equation}
Replacing $t$ by $1-t$ and using
$P_d^{(z,-z)}(-u)=(-1)^d P_d^{(-z,z)}(u)$ shows that the integral
is odd in $z$ for odd $d$ and even in $z$ for even $d$.
For odd $d$, setting $z=0$ gives $T_d(0)=0$.

Suppose now that $d$ is even. The derivative of the integral at
zero vanishes, so differentiating \eqref{eq:Jacobi-integral} at zero gives
\[
 \sum_{k=0}^d\frac{(-d)_k(d+1)_k(1/2)_k}{(k!)^3}H_k
 =H_d T_d(0).
\]
In Watson's summation formula \cite[(2.34)]{MaoPan}, take the upper
parameters $-d,1/2,d+1+z$. The series terminates, and simplifying
the gamma quotients gives
\begin{equation}\label{eq:finite-Watson}
 \sum_{k=0}^d
 \frac{(-d)_k(d+1+z)_k(1/2)_k}{(1+z/2)_k(k!)^2}
 =\frac{(1/2)_{d/2}\bigl((1+z)/2\bigr)_{d/2}}
 {(d/2)!\,(1+z/2)_{d/2}}.
\end{equation}
Setting $z=0$ gives the stated value of $T_d(0)$. On differentiating
at zero, the factor $1/(1+z/2)_k$ contributes $-H_k/2$ times the
corresponding summand at zero. Hence
\[
 T_d'(0)-\frac12H_d T_d(0)
 =\frac{T_d(0)}2\sum_{j=1}^{d/2}
   \left(\frac{2}{2j-1}-\frac1j\right)
 =T_d(0)(H_d-H_{d/2}),
\]
which proves \eqref{eq:Watson-derivative}.
\end{proof}

\section{Binomial sums and harmonic congruences for split primes}

Let $p>3$ be a prime with $p\equiv1,3\pmod8$ and write $p=x^2+2y^2$.
We use the known congruences
\begin{align}
 \sum_{k=0}^{p-1}\frac{\binom{2k}k^2\binom{4k}{2k}}{256^k}
 &\equiv4x^2-2p\pmod{p^2},\label{eq:CM-A}\\
 (-1)^{(p-1)/2}\sum_{k=0}^{p-1}\frac{\binom{2k}k^3}{(-64)^k}
 &\equiv4x^2-2p\pmod{p^2}.\label{eq:CM-B}
\end{align}
For \eqref{eq:CM-A}, see Mortenson \cite{Mor} when $p\equiv1\pmod8$
and Z.-W. Sun \cite[Theorem~1.3(ii)]{SW2012} when $p\equiv3\pmod8$.
The second author proved \eqref{eq:CM-B} in
\cite[Theorem~3.4(iv)]{S2013} with the sum ending at $(p-1)/2$.
Extending it to $p-1$ adds only multiples of $p^3$, since
$p\mid\binom{2k}k$ for $(p-1)/2<k<p$.

For any prime $p>3$, it follows from \cite[Theorem~3.2]{S2008} that
\begin{equation}\label{eq:harmonic-identities}
 pH_{(p-1)/2}\equiv-2(2^{p-1}-1),\qquad
 pH_{\lfloor p/4\rfloor}\equiv-3(2^{p-1}-1)\pmod{p^2}.
\end{equation}

\section{The first congruence of Conjecture 2.2}

For $p=3$, \eqref{eq:split-p} and \eqref{eq:split-p2} follow from
$S_1=4$, $S_4=676$, and $3=1^2+2\cdot1^2$. Now let $p>3$ be a prime
with $p\equiv1,3\pmod8$. Then $\lfloor p/4\rfloor$ is even.
At $n=(p-1)/2$ the first two upper parameters in
\eqref{eq:S-hyper} are $-\lfloor p/4\rfloor$ and
$1+\lfloor p/4\rfloor-p/2$ in some order. Thus
\[
 S_{(p-1)/2}=2^{p-1}T_{\lfloor p/4\rfloor}(-p/2).
\]
The coefficients of $T_{\lfloor p/4\rfloor}$ are $p$-integral.
Expanding at zero and using Lemma~\ref{lem:Watson} and
$2^{p-1}\equiv1\pmod p$, we obtain
\begin{equation}\label{eq:S-W}
 S_{(p-1)/2}\equiv T_{\lfloor p/4\rfloor}(0)
 \left(2^{p-1}-\frac{3p}{4}H_{\lfloor p/4\rfloor}
              +\frac p2H_{\lfloor p/8\rfloor}\right)\pmod{p^2}.
\end{equation}

To compare this with \eqref{eq:CM-A}, we adapt the interpolation
argument of Mao and Pan \cite[proof of Theorem~2.9]{MaoPan}.
Consider the polynomial
\[
 \sum_{k=0}^{p-1}
 \frac{(x-\lfloor p/4\rfloor)_k(1+\lfloor p/4\rfloor-x)_k(1/2)_k}{(k!)^3}.
\]
At $x=0$ the first factor terminates the sum at $\lfloor p/4\rfloor$.
At $x=p$ the second terminates it at $p-1-\lfloor p/4\rfloor$.
At $x=p/4$ the first two upper parameters are $1/4$ and $3/4$
in some order, and
\[
 \frac{(1/4)_k(3/4)_k(1/2)_k}{(k!)^3}
 =\frac{\binom{2k}k^2\binom{4k}{2k}}{256^k}.
\]
The polynomial has $p$-integral coefficients, so at $p$ and $p/4$
only its constant and linear terms contribute modulo $p^2$.
Linear interpolation therefore gives
\begin{equation}\label{eq:interpolation}
 \sum_{k=0}^{p-1}\frac{\binom{2k}k^2\binom{4k}{2k}}{256^k}
 \equiv\frac34 T_{\lfloor p/4\rfloor}(0)
       +\frac14 T_{p-1-\lfloor p/4\rfloor}(0)\pmod{p^2}.
\end{equation}

By Lemma~\ref{lem:Watson}, reversing the odd factors in the numerator gives
\[
 T_{p-1}(0)=\prod_{j=1}^{(p-1)/2}\left(1-\frac p{2j}\right)^2
 \equiv1-pH_{(p-1)/2}\pmod{p^2}.
\]
Cancelling the last $\lfloor p/8\rfloor$ factors in the product
$\prod_{j=1}^{(p-1)/2}((2j-1)/(2j))^2$ gives
\begin{align*}
 \frac{T_{p-1-\lfloor p/4\rfloor}(0)}{T_{p-1}(0)}
 &=\prod_{j=1}^{\lfloor p/8\rfloor}\left(\frac{p-2j+1}{p-2j}\right)^2\\
 &=T_{\lfloor p/4\rfloor}(0)\prod_{j=1}^{\lfloor p/8\rfloor}
   \left(\frac{1-p/(2j-1)}{1-p/(2j)}\right)^2\\
 &\equiv T_{\lfloor p/4\rfloor}(0)
 \bigl(1+2p(H_{\lfloor p/8\rfloor}-H_{\lfloor p/4\rfloor})\bigr)\pmod{p^2}.
\end{align*}
Here the last step follows by separating the even and odd terms of
$H_{\lfloor p/4\rfloor}$. Now write $p=x^2+2y^2$ as in
Theorem~\ref{thm:split}. Substituting in \eqref{eq:interpolation}
and using \eqref{eq:CM-A}, we get
\begin{equation}\label{eq:CM-Watson}
 4x^2-2p\equiv T_{\lfloor p/4\rfloor}(0)
 \left(1-\frac p4H_{(p-1)/2}
       +\frac p2(H_{\lfloor p/8\rfloor}-H_{\lfloor p/4\rfloor})\right)
 \pmod{p^2}.
\end{equation}
Comparing \eqref{eq:S-W} and \eqref{eq:CM-Watson} cancels the terms
involving $H_{\lfloor p/8\rfloor}$. By \eqref{eq:harmonic-identities},
\begin{equation}\label{eq:first-compact}
 \begin{aligned}
 S_{(p-1)/2}
 &\equiv(4x^2-2p)
 \left(2^{p-1}+\frac p4\bigl(H_{(p-1)/2}-H_{\lfloor p/4\rfloor}\bigr)\right)\\
 &\equiv(4x^2-2p)\frac{5\cdot2^{p-1}-1}{4}
 \equiv(5\cdot2^{p-1}-1)x^2-2p\pmod{p^2}.
 \end{aligned}
\end{equation}
This proves \eqref{eq:split-p}.

\section{An elementary prime-square lift}

Let $p\ge5$ be prime. For $0\le k\le i<p$ and $0\le\ell\le j<p$,
expanding the factorials gives
\begin{equation}\label{eq:two-digits}
 \binom{ip+j}{kp+\ell}\equiv\binom ik\binom j\ell
 \bigl(1+p(iH_j-kH_\ell-(i-k)H_{j-\ell})\bigr)\pmod{p^2}.
\end{equation}
Here we used Babbage's congruence
$\binom{ip}{kp}\equiv\binom ik\pmod{p^2}$, which follows by grouping
the factors prime to $p$ into full blocks and using
$H_{p-1}\equiv0\pmod p$.

\begin{lemma}\label{lem:digit-lift}
For every prime $p\ge5$,
\begin{equation}\label{eq:digit-lift}
 S_{(p^2-1)/2}\equiv S_{(p-1)/2}\!
 \sum_{j=0}^{(p-1)/2}\binom{(p-1)/2}j\binom{2j}j
 \binom{p-1-2j}{(p-1)/2-j}\left(1+\frac p2H_j\right)
 \pmod{p^2}.
\end{equation}
\end{lemma}

\begin{proof}
In \eqref{eq:S-convolution} take $n=(p^2-1)/2$ and write
$k=ip+j$ with $0\le j<p$. Both digits of $n$ are $(p-1)/2$.
If $j>(p-1)/2$, the units digit of $n-k$ is also greater than
$(p-1)/2$. By Kummer's theorem each of the three binomial
coefficients in \eqref{eq:S-convolution} is then divisible by $p$.
It suffices to sum over $0\le i,j\le(p-1)/2$.

By \eqref{eq:two-digits}, the summand at $ip+j$ is congruent
modulo $p^2$ to the product of the $i$th and $j$th summands of
$S_{(p-1)/2}$ in \eqref{eq:S-convolution}, multiplied by
\[
 \begin{aligned}
 1&+\frac{p(p-1)}{2}H_{(p-1)/2}+pi(2H_{2j}-3H_j)\\
  &+p\left(\frac{p-1}{2}-i\right)
       \bigl(2H_{p-1-2j}-3H_{(p-1)/2-j}\bigr).
 \end{aligned}
\]
Replacing $(i,j)$ by $((p-1)/2-i,(p-1)/2-j)$ preserves the product
and interchanges the last two terms. They therefore contribute
equally to the double sum. By symmetry, weighting each summand of
$S_{(p-1)/2}$ by its index gives a total of $(p-1)S_{(p-1)/2}/4$.
Thus the double sum reduces to $S_{(p-1)/2}$ times the sum over $j$
with each summand of \eqref{eq:S-convolution} multiplied by
\[
 1-\frac p2\bigl(H_{(p-1)/2}+2H_{2j}-3H_j\bigr)\pmod{p^2}.
\]
Now
\begin{equation}\label{eq:harmonic-reflection}
 H_{(p-1)/2-j}
 =H_{(p-1)/2}-\sum_{t=1}^j\frac{2}{p+1-2t}
 \equiv H_{(p-1)/2}+2H_{2j}-H_j\pmod p.
\end{equation}
Thus the factor is congruent to
$1+\frac p2(2H_j-H_{(p-1)/2-j})$ modulo $p^2$.
The $j$th summand is symmetric under $j\mapsto(p-1)/2-j$, so
the two harmonic numbers give equal sums. This proves \eqref{eq:digit-lift}.
\end{proof}

\begin{proof}[Proof of \eqref{eq:split-p2} for $p>3$]
Let $p\equiv1,3\pmod8$. For $0\le j\le(p-1)/2$ we have
\begin{align}
 \binom{2j}j
 &=(-4)^j\binom{-1/2}j
 =(-4)^j\binom{(p-1)/2}j
    \prod_{t=(p+1)/2-j}^{(p-1)/2}\left(1-\frac p{2t}\right)
 \notag\\
 &\equiv(-4)^j\binom{(p-1)/2}j
 \left(1+\frac p2(H_{(p-1)/2-j}-H_{(p-1)/2})\right)\pmod{p^2}.
 \label{eq:central-expansion}
\end{align}
By \eqref{eq:harmonic-identities},
$2^{p-1}\equiv1-\frac p2H_{(p-1)/2}\pmod{p^2}$.
Applying \eqref{eq:central-expansion} at $j$ and $(p-1)/2-j$ gives
\begin{align*}
 &\binom{(p-1)/2}j\binom{2j}j\binom{p-1-2j}{(p-1)/2-j}\\
 &\quad\equiv(-1)^{(p-1)/2}\binom{(p-1)/2}j^{\!3}
 \left(1+\frac p2(H_j+H_{(p-1)/2-j}-3H_{(p-1)/2})\right)\pmod{p^2}.
\end{align*}
Comparing this with the cube of \eqref{eq:central-expansion}, we find
\begin{equation}\label{eq:weighted-cube}
 \begin{aligned}
 &\frac{(-1)^{(p-1)/2}}{(-64)^j}\binom{2j}j^3\\
 &\quad\equiv\binom{(p-1)/2}j\binom{2j}j\binom{p-1-2j}{(p-1)/2-j}
 \left(1+\frac p2(2H_{(p-1)/2-j}-H_j)\right)\pmod{p^2}.
 \end{aligned}
\end{equation}
By symmetry, summing the right side of \eqref{eq:weighted-cube} over
$0\le j\le(p-1)/2$ gives the sum in \eqref{eq:digit-lift}.
Extending the sum on the left to $j=p-1$ adds only multiples of $p^3$.
Hence \eqref{eq:CM-B} and
\eqref{eq:first-compact} give
\begin{align*}
 S_{(p^2-1)/2}
 &\equiv(-1)^{(p-1)/2}S_{(p-1)/2}
 \sum_{j=0}^{p-1}\frac{\binom{2j}j^3}{(-64)^j}\\
 &\equiv \frac{5\cdot2^{p-1}-1}{4}(4x^2-2p)^2\\
 &\equiv4(5\cdot2^{p-1}-1)x^4-16x^2p\pmod{p^2}.
 \qedhere
\end{align*}
\end{proof}

\section{The sharp inert-prime congruence modulo \texorpdfstring{$p^3$}{p cubed}}

Throughout this section let $p$ be a prime with $p\equiv5,7\pmod8$.
Then $(p^2-1)/4$ is even and $\lfloor p/4\rfloor$ is odd.
For a nonzero integer $m$, let $\nu_p(m)$ be the greatest integer $s$
such that $p^s\mid m$ but $p^{s+1}\nmid m$.

\begin{lemma}\label{lem:coefficient-divisibility}
Every coefficient of $T_{(p^2-1)/4}(px)$ is divisible by $p$ in $\Z_p$.
\end{lemma}

\begin{proof}
In \eqref{eq:T-definition}, group the terms of $T_{(p^2-1)/4}(px)$
into blocks $k=ip+j$, where $0\le j<p$. The initial term of each
block, at $k=ip$, belongs to $\Z_p[x]$. Indeed, each of the three
rising factorials contains $i$ factors divisible by $p$ in $\Z_p[x]$,
and $\nu_p((ip)!)=i$ since $ip<p^2$.

Within the block, the term at $ip+j$ is the initial term multiplied by
\begin{equation}\label{eq:block}
 \frac{(ip+(1-p^2)/4)_j(ip+(p^2+3)/4+px)_j(ip+1/2)_j}
      {(ip+1)_j^3}
 \equiv\frac{(1/4)_j(3/4)_j(1/2)_j}{(j!)^3}\pmod p,
\end{equation}
since none of the additional denominator factors is divisible by $p$.
Modulo $p$, the parameters $1/4,3/4$ are $-\lfloor p/4\rfloor$ and
$1+\lfloor p/4\rfloor$ in some order. Thus the multiplier vanishes
modulo $p$ for $j>\lfloor p/4\rfloor$.

Even the last block contains all terms up to $j=\lfloor p/4\rfloor$.
Indeed, the least residue of $(p^2-1)/4$ modulo $p$ is $(p-1)/4$
if $p\equiv5\pmod8$ and $(3p-1)/4$ if $p\equiv7\pmod8$.
Consequently, the sum of each block is congruent modulo $p$ to its
initial term times $T_{\lfloor p/4\rfloor}(0)$. This value is zero
by Lemma~\ref{lem:Watson}, since $\lfloor p/4\rfloor$ is odd.
\end{proof}

\begin{lemma}\label{lem:central-prime-square}
For any prime $p\equiv 5,7\pmod 8$,
\begin{equation}\label{eq:central-quotient}
 \frac1p\binom{(p^2-1)/4}{(p^2-1)/8}\equiv-1\pmod p.
\end{equation}
\end{lemma}

\begin{proof}
For $0\le i,j<p$, removing the factors divisible by $p$ and applying
Wilson's theorem to each full block gives
\[
 \frac{(ip+j)!}{p^i}\equiv(-1)^i i!j!\pmod p.
\]
We also use Wilson's reflection identity
$j!(p-1-j)!\equiv(-1)^{j+1}\pmod p$.

If $p\equiv7\pmod8$, the base-$p$ expansions are
\[
 \frac{p^2-1}{4}=\frac{p-3}{4}\,p+\frac{3p-1}{4},\qquad
 \frac{p^2-1}{8}=\frac{p-7}{8}\,p+\frac{7p-1}{8}.
\]
Doubling the second number produces one carry. The two digits
in each expansion add to $p-1$, and $(p-3)/4$ is odd. Hence
\[
 \frac1p\binom{(p^2-1)/4}{(p^2-1)/8}
 \equiv-\frac{\bigl(\tfrac{p-3}{4}\bigr)!\,\bigl(\tfrac{3p-1}{4}\bigr)!}
 {\Bigl(\bigl(\tfrac{p-7}{8}\bigr)!\,\bigl(\tfrac{7p-1}{8}\bigr)!\Bigr)^2}\equiv-1\pmod p.
\]

If $p\equiv5\pmod8$, the expansions are
\[
 \frac{p^2-1}{4}=\frac{p-1}{4}\,p+\frac{p-1}{4},\qquad
 \frac{p^2-1}{8}=\frac{p-5}{8}\,p+\frac{5p-1}{8}.
\]
Again there is one carry. Reflecting the factorial of the units
digit $(5p-1)/8$ gives
\[
 \frac1p\binom{(p^2-1)/4}{(p^2-1)/8}
 \equiv-\left(\frac{\bigl(\tfrac{p-1}{4}\bigr)!\,\bigl(\tfrac{3p-7}{8}\bigr)!}
                       {\bigl(\tfrac{p-5}{8}\bigr)!}\right)^2\pmod p.
\]
Separate the even and odd factors of $((p-1)/4)!$.
Since $2j+1\equiv-2((p-1)/2-j)\pmod p$, we have
\[
 \frac{\bigl(\tfrac{p-1}{4}\bigr)!}{\bigl(\tfrac{p-5}{8}\bigr)!}
 =2^{(p-5)/8}\prod_{j=0}^{(p-5)/8}(2j+1)
 \equiv(-1)^{(p+3)/8}2^{(p-1)/4}
 \frac{\bigl(\tfrac{p-1}{2}\bigr)!}{\bigl(\tfrac{3p-7}{8}\bigr)!}\pmod p.
\]
Thus the squared factorial ratio in the binomial congruence is
congruent to $2^{(p-1)/2}\bigl((\tfrac{p-1}{2})!\bigr)^2$ modulo $p$.
The first factor is $-1$ modulo $p$ by Euler's criterion and the
supplementary law for $2$, and the second is $-1$ by Wilson's
theorem. This proves \eqref{eq:central-quotient}.
\end{proof}

\begin{proof}[Proof of \eqref{eq:inert-p2}]
By Lemmas~\ref{lem:Watson} and~\ref{lem:central-prime-square},
\[
 T_{(p^2-1)/4}(0)
 =4^{-(p^2-1)/4}\binom{(p^2-1)/4}{(p^2-1)/8}^{\!2}
 \equiv p^2\pmod{p^3},
\]
since $4^{(p^2-1)/4}\equiv1\pmod p$.
The coefficient of $x$ in $T_{(p^2-1)/4}(px)$ is
\[
 pT_{(p^2-1)/4}'(0)=pT_{(p^2-1)/4}(0)
 \left(\frac32H_{(p^2-1)/4}-H_{(p^2-1)/8}\right)\in p^2\Z_p,
\]
because both harmonic numbers have $p$-adic valuation at least $-1$.
By Lemma~\ref{lem:coefficient-divisibility}, every coefficient of
degree at least two is divisible by $p$. At $x=-p/2$, all
nonconstant terms therefore vanish modulo $p^3$. By \eqref{eq:S-hyper},
\[
 S_{(p^2-1)/2}
 =4^{(p^2-1)/2}T_{(p^2-1)/4}(-p^2/2)
 \equiv T_{(p^2-1)/4}(0)\equiv p^2\pmod{p^3}.
 \qedhere
\]
\end{proof}

\section{Divisibility at every inert prime power}

Let $n=\sum_{j=0}^s n_jp^j$ be the base-$p$ expansion of $n$.
For the sequence $S_n$, Delaygue's digit-divisibility theorem
\cite[Theorem~2]{Delaygue} gives
\begin{equation}\label{eq:Delaygue-special}
 \nu_p(S_n)\ge \#\{j:p\mid S_{n_j}\}.
\end{equation}
Gorodetsky \cite[Corollary~2.5]{Gorodetsky} records this bound
explicitly for the sequence $\mathbf E$ with parameters $(12,32,4)$.

To check the hypotheses, we express \eqref{eq:S-even} as a constant term,
\[
 S_n=\operatorname{CT}_{X,Y}\bigl(4+(X+X^{-1})(Y+Y^{-1})\bigr)^n.
\]
The Newton polygon of the Laurent polynomial is $[-1,1]^2$, whose
only interior lattice point is the origin. By \eqref{eq:recurrence},
the generating function $\sum_{n\ge0}S_n z^n$ is annihilated by
\[
 \theta^2-4z(3\theta^2+3\theta+1)+32z^2(\theta+1)^2,
 \qquad\theta=z\frac{d}{dz}.
\]
The constant term in $z$ is $\theta^2$, which takes unit values on
$\Z_p^\times$, and the coefficient of $z^2$ is divisible by
$(\theta+1)^2$. Thus the operator is of type~I in Delaygue's
terminology, and his theorem applies.

Let $p$ be a prime with $p\equiv5,7\pmod8$. Comparing
\eqref{eq:recurrence} with \cite[(1)]{JV}, we see that the
Catalan--Larcombe--French numbers are $2^nS_n$. Since $p$ is odd,
it follows from Jarvis and Verrill \cite[Corollary~2.3]{JV} that
$S_{(p-1)/2}\equiv0\pmod p$.
For every integer $r\ge1$, the base-$p$ expansion of
\[
 \frac{p^r-1}{2}=\frac{p-1}2\big(1+p+\cdots+p^{r-1}\big)
\]
consists of $r$ copies of the digit $(p-1)/2$. Applying
\eqref{eq:Delaygue-special} gives
$\nu_p(S_{(p^r-1)/2})\ge r$, proving \eqref{eq:inert-all} and
completing the proof of Theorem~\ref{thm:inert}.

\end{document}